\documentclass[12pt]{article}

\usepackage[top=2.55cm,bottom=2.55cm,left=2.70cm,right=2.70cm]{geometry}
\usepackage[T1]{fontenc}
\usepackage{lmodern}
\usepackage{amsmath,amssymb,amsthm}
\usepackage{xcolor}
\usepackage[numbers,sort&compress]{natbib}
\usepackage{microtype}
\usepackage{comment}
\usepackage{needspace}
\usepackage[hidelinks]{hyperref}
\hypersetup{pdftitle={A step toward Large and Small Quasi-kernel Conjectures},
 pdfauthor={Xiaoyi Wang, Bo Deng, Bin Chen}}
\allowdisplaybreaks[2]
\newcommand{\N}{N^+}
\newcommand{\E}{\mathcal E}

\newtheorem{theorem}{Theorem}[section]
\newtheorem{lemma}[theorem]{Lemma}
\newtheorem{proposition}[theorem]{Proposition}

\newtheorem{conjecture}[theorem]{Conjecture}
\theoremstyle{remark}

\begin{document}

\title{A step toward Large and Small Quasi-kernel Conjectures}
\author{Xiaoyi Wang$^a$, \; Bin Chen$^b$\thanks{Email address: cbfzu03@163.com}\\[2mm]
\small $^a$School of Mathematics and Statistics, Qinghai Normal University, Xining, China\\
\small $^b$School of Mathematics and Statistics, Fuzhou University, Fujian, China}
\date{}
\maketitle

\begin{abstract}
A quasi-kernel of a digraph is an independent set from which every vertex can be reached via a directed path of length at most two. Spiro conjectured that every digraph on $n$ vertices has a quasi-kernel whose closed out-neighborhood contains at least $n/2$ vertices. In this paper, we prove that every digraph $D$ on $n$ vertices admits a quasi-kernel $Q$ such that
\[
 |N_D^+[Q]|\ge c_1 n^{3/4}
\]
for some absolute constant $c_1>0$. More generally, the vertex set of $D$ can be covered by the closed out-neighborhoods of $O(\ell^{1/4})$ quasi-kernels, where $\ell$ is the number of vertices belonging to some quasi-kernel. We also prove that every source-free digraph on $n$ vertices has a quasi-kernel $Q$ such that
\[
 |Q|\le n-c_2n^{4/5},
\]
for some absolute constant $c_2>0$. These results improve the bounds of Rutschmann and Spiro. The main idea of the proof is to count sequences obtained by successively deleting the closed out-neighborhoods of maximal quasi-kernels.
\end{abstract}

{\bf AMS}\,: 05C20; 05C35; 05C69.


\section{Introduction}

All digraphs considered in this paper are finite and have neither loops nor parallel arcs; opposite arcs are allowed. Let $D=(V,A)$ be a digraph with vertex set $V=V(D)$ and arc set $A=A(D)$. For any set $X\subseteq V(D)$, let $N_D^+(X)=\{v\in V(D)\setminus X:\,(u,v)\in A(D)\text{ for some }u\in X\}$ be the \emph{open out-neighborhood} of $X$, and let $N_D^+[X]=X\cup N_D^+(X)$ be its \emph{closed out-neighborhood}. For a vertex $v$, write $N_D^+(v)=N_D^+(\{v\})$. A set of vertices is \emph{independent} if there is no arc connecting any two of them. A \emph{quasi-kernel} $Q$ of $D$ is an independent set such that every vertex of $D$ is reachable from some vertex of $Q$ by a directed path of length at most two.

A classical result due to Chv\'atal and Lov\'asz~\cite{CL} states that every digraph admits a quasi-kernel. A \emph{source} of a digraph is a vertex of in-degree zero, and a digraph is said to be \emph{source-free} if it contains no source. Observe that every quasi-kernel contains all sources. In 1976, P.~L.~Erd\H{o}s and L.~A.~Sz\'ekely proposed the following conjecture (see~\cite{KLS,Survey}).

\begin{conjecture}[Small Quasi-kernel Conjecture]\label{conj:small}
Every source-free digraph $D$ has a quasi-kernel $Q$ with
\[
 |Q|\le \frac{|V(D)|}{2}.
\]
\end{conjecture}

Disjoint unions of directed cycles of length four show that the coefficient $1/2$ cannot be improved. Spiro~\cite{SpiroGeneral} raised a related conjecture concerning the closed out-neighborhood of a quasi-kernel.

\begin{conjecture}[Large Quasi-kernel Conjecture]\label{conj:large}
Every digraph $D$ has a quasi-kernel $Q$ such that
\[
 |N_D^+[Q]|\ge \frac{|V(D)|}{2}.
\]
\end{conjecture}

The coefficient $1/2$ is asymptotically best possible, as can be seen by considering regular tournaments. Spiro~\cite{SpiroGeneral} showed that Conjecture~\ref{conj:small} implies Conjecture~\ref{conj:large}. Ai, Liu and Peng~\cite{ALP} proved that, for a fixed $0<\alpha\le 1/2$, if every digraph $D$ has a quasi-kernel $Q$ with $|N_D^+[Q]|\ge\alpha |V(D)|$, then every source-free digraph on $n$ vertices has a quasi-kernel of size at most $n/(1+\alpha)$. Ai, Gutin, Liu and Meng~\cite{AGLM} subsequently proved the equivalence of the bound $|N_D^+[Q]|\ge\alpha |V(D)|$ for all digraphs and the bound $|Q|\le (1-\alpha)|V(D)|$ for all source-free digraphs.

For general digraphs on $n\ge2$ vertices, Rutschmann~\cite{Rutschmann} proved a lower bound of order $n^{2/3}/(\log n)^{2/3}$ for the size of the closed out-neighborhood of some quasi-kernel. Very recently, Spiro~\cite{Spiro} proved that every digraph on $n$ vertices has a quasi-kernel $Q$ with $|N_D^+[Q]|\ge n^{2/3}/64$, and that every source-free digraph on $n\ge2$ vertices has a quasi-kernel of size at most $n-n^{3/4}/768$.

 Motivated by above work, we further explore Conjectures~\ref{conj:small} and~\ref{conj:large} and obtain the following theorem, improving both exponents of~$n$.

\Needspace{7\baselineskip}
\begin{theorem}\label{thm:bounds}
There are absolute constants $c_1,c_2>0$ such that the following statements hold.
\begin{enumerate}
\item[$(\mathrm{i}).$] Every digraph $D$ on $n\ge1$ vertices has a quasi-kernel $Q$ such that
\[
 |N_D^+[Q]|\ge c_1 n^{3/4}.
\]
\item[$(\mathrm{ii}).$] Every source-free digraph $D$ on $n\ge2$ vertices has a quasi-kernel $Q$ such that
\[
 |Q|\le n-c_2 n^{4/5}.
\]
\end{enumerate}
\end{theorem}

In fact, we prove a stronger result in terms of the vertices belonging to quasi-kernels. Following Rutschmann \cite{Rutschmann} and
Spiro \cite{Spiro}, we call a vertex eligible
if it belongs to some quasi-kernel, and denote the set of eligible vertices of $D$ by $\E(D)$. Let $\kappa(D)$ be the least number of quasi-kernels of $D$ whose closed out-neighborhoods cover $V(D)$, with $\kappa(\varnothing)=0$. We obtain the following.

\begin{theorem}\label{thm:main}
Let $D$ be a nonempty digraph and put $\ell=|\E(D)|$. Then
\[
 \max_Q |\N_D[Q]\cap\E(D)|\gg \ell^{3/4},
 \qquad \kappa(D)\ll \ell^{1/4},
\]
where the maximum is taken over all quasi-kernels of $D$. Consequently, for every nonnegative weight function $w$ on $V(D)$, there is a quasi-kernel $Q$ of $D$ such that
\[
 w(\N_D[Q])\gg \frac{w(V(D))}{\ell^{1/4}},
 \qquad w(S)=\sum_{v\in S}w(v).
\]
All implicit constants are absolute.
\end{theorem}

Taking unit weights and using $\ell\le |V(D)|$, one can obtain Theorem~\ref{thm:bounds}\textup{(i)}. To prove Theorem~\ref{thm:bounds}\textup{(ii)}, we use the connection between large and small quasi-kernels. Spiro~\cite{Spiro} showed that a lower bound of order $n^\alpha$ for large quasi-kernels, where $0<\alpha<1$, yields an upper bound of the form $n-\Omega(n^{1/(2-\alpha)})$ for small quasi-kernels. Taking $\alpha=3/4$ in Spiro's result gives the exponent $4/5$. We also point out that Theorem~\ref{thm:bounds}\textup{(ii)} can be deduced from the covering estimate in our Theorem~\ref{thm:main}.

For a nonempty digraph~$D$, write
\[
 E=\E(D),\qquad \ell=|E|,\qquad
 r=\max_Q|\N_D[Q]\cap E|,\qquad x=\ell/r.
\]
With this notation, the first assertion of Theorem~1.4
amounts to proving $r\gg x^3$. The covering estimate is then obtained by applying this bound repeatedly to the remaining digraph.

We make use of a deletion procedure employed by Spiro~\cite[Section~4]{Spiro}, based on the construction of Chv\'atal and Lov\'asz. At each step, we take a maximal quasi-kernel of the remaining digraph and remove its closed out-neighborhood. There is a quasi-kernel of~$D$ whose closed out-neighborhood contains all the sets chosen during this procedure. Moreover, their union alone suffices to recover the chosen quasi-kernels in the order in which they were selected. Spiro \cite{Spiro} obtains $r\gg x^2$
by arranging several deletion sequences in an array
and counting arcs between the chosen sets.

Rather than counting arcs, we enumerate the possible deletion sequences. To this end, whenever a set of vertices is contained in a maximal quasi-kernel, we select one such quasi-kernel according to a fixed rule. A sequence can then be specified by giving the union of its witness sets and indicating the step to which each witness belongs. The extension property guarantees that all these witnesses lie in a set of cardinality at most~$r$, while independent sets furnish a lower bound for the number of possible choices.

Before comparing the two counts, we need some control over the residual digraphs. In particular, there may initially be too many maximal quasi-kernels. Two applications of the counting argument for complete unions of layers yield a residual digraph with at most~$\exp(O(r/x))$ maximal quasi-kernels, at the expense of relatively few eligible vertices. This bound persists under further deletions.

We must also account for witnesses with small out-degree. For this purpose, we retain entire layers at regular intervals and use the resulting counting estimate to bound the efficiency of deletions involving marked vertices. Indeed, if every deletion removes few marked vertices relative to its cost, then there are few arcs among the marked vertices, and the closed out-neighborhood of any quasi-kernel contains only a small proportion of them. On the other hand, the independent subsets of the marked set provide sufficiently many choices of quasi-kernels to contradict the counting bound. Iterating the resulting efficient deletion procedure, we can clear the marked low-degree vertices at a cost of~$o(\ell)$. We use this procedure to locate suitable witnesses in the current digraph, leaving the main deletion sequence unaffected.

We then consider deletion sequences of length~$\asymp x$, with at most~$O(x)$ witnesses chosen at each step. A few out-neighbors of these witnesses suffice to identify their respective layers. If~$u\asymp x^2$ is the total witness budget, the construction gives at least~$(cx)^u$ sequences, while the number of possible records is bounded above by
\[
 \exp(O(r/x)+o(u))
 \bigl(C\max\{1,r/u\}\bigr)^u.
\]
It suffices to consider~$r\le x^3$, in which case the exponential factor is~$\exp(O(u))$. Taking~$u$th roots and comparing the bounds, we obtain~$r/u\gg x$.

The idea of recovering a combinatorial configuration from a small amount of information also appears in the Kleitman--Winston method for counting independent sets; see Samotij~\cite[Section~2]{Samotij}. Here the quasi-kernel extension property restricts the set in which the witnesses may lie, and the directions of the arcs determine how their indices are recovered. The argument does not require a container theorem.

Sections~\ref{sec:deletions} and~\ref{sec:counting} contain the preliminary results on deletion sequences and their enumeration. In Section~\ref{sec:control} we establish the two reductions needed for the proof of Theorem~\ref{thm:main} and Theorem~\ref{thm:bounds}\textup{(i)}, given in Section~\ref{sec:eligible}. 

\section{Preliminaries}\label{sec:deletions}

Given a digraph $D$ and a set $S\subseteq V(D)$, we denote $D[S]$ to be the subdigraph induced by $S$, and write $D-S$ for $D[V(D)\setminus S]$. We shall distinguish between minimum quasi-kernels, which have least cardinality, and maximal quasi-kernels, where maximality is taken with respect to inclusion. For the empty digraph, the empty set is its only quasi-kernel.

For nonnegative quantities~$f$ and~$g$, the notation~$f\ll g$, or equivalently~$f=O(g)$, means that there exists an absolute constant~$C>0$ such that $f\le Cg$. The reverse inequality is denoted by~$f\gg g$, and we write~$f\asymp g$ when both estimates hold. All logarithms are natural.
We will use the following extension lemma  which is  given by Spiro~\cite{Spiro}.

\begin{lemma}[\cite{Spiro}]\label{lem:lift}
Let~$I$ be an independent set of a digraph~$F$ and let~$F'=F-\N_F[I]$. Every quasi-kernel~$R$ of~$F'$ extends to a quasi-kernel~$Q$ of~$F$ satisfying
\[
 R\subseteq Q,\qquad
 I\cup\N_{F'}[R]\subseteq\N_F[Q].
\]
\end{lemma}

We regard the empty set as a quasi-kernel of the empty digraph. Applying Lemma~\ref{lem:lift} with~$I$ a singleton proves existence by induction on the number of vertices.

Starting with a digraph~$F_1$, consider a sequence of deletions
\[
 F_{i+1}=F_i-\N_{F_i}[I_i]\qquad(1\le i\le t),
\]
where~$I_i$ is independent in~$F_i$. We call each graph obtained in this way a \emph{residual digraph} of~$F_1$, including~$F_1$ itself. 

The following two consequences of Lemma~\ref{lem:lift}
are due to Spiro~\cite{Spiro}
and will be used repeatedly.
\begin{itemize}
\item Every quasi-kernel of a residual digraph extends to a quasi-kernel of the starting graph. In particular, if~$G$ is a residual digraph of~$F$, then
\begin{equation}\label{eq:eligible-monotone}
 \E(G)\subseteq \E(F)\cap V(G).
\end{equation}
\item There exists a quasi-kernel~$K$ of~$F_1$ with
\begin{equation}\label{eq:aggregate}
 \bigcup_{i=1}^t I_i\subseteq \N_{F_1}[K].
\end{equation}
\end{itemize}
For the second assertion, start with any quasi-kernel~$R_{t+1}$ of~$F_{t+1}$. Working backwards from $i=t$ to $i=1$, we apply Lemma~\ref{lem:lift} at each stage to obtain a quasi-kernel~$R_i$ of~$F_i$ satisfying
\[
I_i\cup\N_{F_{i+1}}[R_{i+1}]
\subseteq\N_{F_i}[R_i].
\]
It follows recursively that
\[
\bigcup_{j=i}^t I_j\subseteq\N_{F_i}[R_i].
\]
In particular, $R_1$ has the required covering property. If necessary, we extend $R_1$ to a maximal quasi-kernel and take the resulting set as~$K$.

Throughout the proof, we fix the initial digraph $D$
and the associated parameters $E$, $\ell$, $r$ and $x$. Whenever~$F$ is a residual digraph of~$D$, we use the notation
\[
E_F=V(F)\cap E.
\]
Thus~$E_F$ records eligibility in~$D$, rather than in~$F$. In particular, by~\eqref{eq:eligible-monotone}, we have $\E(F)\subseteq E_F$, and the inclusion may be strict.

Since every quasi-kernel of~$F$ extends to a quasi-kernel of~$D$, the definition of~$r$ gives
\[
Q\subseteq E_F,\qquad
|\N_F[Q]\cap E_F|\le r
\]
for every quasi-kernel~$Q$ of~$F$.

Suppose now that each $I_i$ in the deletion sequence
is a quasi-kernel of $F_i$. These sets are pairwise disjoint, and by~\eqref{eq:aggregate} their union is covered by a quasi-kernel of~$D$. Hence
\begin{equation}\label{eq:unioncap}
\sum_{i=1}^t|I_i|
=\left|\bigcup_{i=1}^t I_i\right|
\le r.
\end{equation}
Similarly, every vertex~$v\in E$ belongs to some quasi-kernel of~$D$, whence
\[
|\N_D[\{v\}]\cap E|\le r.
\]
Summing the corresponding out-degrees in~$D[E]$, we find that
\begin{equation}\label{eq:arcbound}
|A(D[E])|
=\sum_{v\in E}|\N_D(v)\cap E|
\le \ell(r-1).
\end{equation}

We call the number of vertices of~$E$ lost in a deletion its \emph{cost}. The estimates above bound the cost of a quasi-kernel deletion, as well as that of a singleton deletion at a vertex of~$E$, by~$r$. The total cost of several successive deletions is simply the number of vertices of~$E$ removed altogether.

Throughout, maximality is understood with respect to inclusion. In particular, a maximal quasi-kernel is a maximal independent set, since any independent superset of a quasi-kernel is again a quasi-kernel. This observation allows us to recover the order of the layers in a deletion sequence.

\begin{lemma}\label{lem:layers}
Let~$Q_1,\ldots,Q_t$ be the nonempty maximal quasi-kernels occurring in a deletion sequence starting at~$F_1$, in the order in which they are chosen. For any~$J\subseteq\{1,\ldots,t\}$, the subdigraph induced by~$\bigcup_{j\in J}Q_j$ uniquely determines the ordered family~$(Q_j)_{j\in J}$.
\end{lemma}

\begin{proof}[\normalfont\bfseries Proof of Lemma~\ref{lem:layers}]
By the deletion rule, there are no arcs from~$Q_i$ to~$Q_j$
whenever~$i<j$. Since~$Q_i$ is a maximal independent set
of~$F_i$ and~$Q_j\subseteq V(F_i)\setminus Q_i$,
every vertex of~$Q_j$ has an out-neighbor in~$Q_i$.

For any nonempty~$J$, let~$i=\min J$ and consider
the induced subdigraph
\[
 F_1\left[\bigcup_{j\in J}Q_j\right].
\]
By the above observations, the vertices of~$Q_i$ have
out-degree zero in this subdigraph, whereas all other
vertices have positive out-degree. Thus the sink set
of this subdigraph is precisely~$Q_i$.

Deleting~$Q_i$ and repeating this procedure on the
remaining induced subdigraph, we recover all the layers
indexed by~$J$ in their original order.
\end{proof}

Let~$M(F)$ denote the number of maximal quasi-kernels
of~$F$, with the convention that~$M(\varnothing)=1$.
We next record another consequence of Lemma~\ref{lem:lift}.

\begin{lemma}\label{lem:monotone}
For every residual digraph~$G$ of~$F$, one has~$M(G)\le M(F)$.
\end{lemma}

\begin{proof}[\normalfont\bfseries Proof of Lemma~\ref{lem:monotone}]
For each maximal quasi-kernel~$R$ of~$G$, choose a maximal quasi-kernel~$Q_R$ of~$F$ containing~$R$. Such an extension exists by repeated application of Lemma~\ref{lem:lift}. Moreover,
\[
Q_R\cap V(G)=R,
\]
because the left-hand side is an independent set in~$G$ containing the maximal independent set~$R$. Thus the map~$R\mapsto Q_R$ is injective.
\end{proof}

\section{Counting deletion sequences}\label{sec:counting}

Fix an ordering of the vertices, and make all subsequent choices according to predetermined rules. Whenever~$T\subseteq V(F)$ is contained in some maximal quasi-kernel of~$F$, let~$Q_F(T)$ denote one such maximal quasi-kernel, chosen by a fixed rule. The rule is only defined on those sets for which such a choice exists. In a deletion sequence we call~$T$ a witness set for the choice~$Q_F(T)$. We use witness sets to specify maximal quasi-kernels without recording all of their vertices.

We shall use the elementary estimate
\begin{equation}\label{eq:binom}
 \sum_{h\le k}\binom Rh\le\binom{R+k}{k}
 \le \bigl(C\max\{1,R/k\}\bigr)^k\qquad(R,k\ge1),
\end{equation}
where~$R,k$ are integers and~$C$ is an absolute constant. The first inequality follows from Vandermonde's identity, and the second from the usual bound for a binomial coefficient. Binomial coefficients outside their natural range are understood to be zero.

\begin{lemma}\label{lem:count}
Let~$F$ be a residual digraph of~$D$, and let~$\mathcal S$ be a family of sequences of~$t$ nonempty maximal quasi-kernel deletions starting at~$F$, where~$t$ is a positive integer. Then
\begin{equation}\label{eq:sequence-count}
 |\mathcal S|\le M(F)2^r.
\end{equation}
Assume further that, at each step of a sequence in~$\mathcal S$, the quasi-kernel chosen in the current residual~$J$ is of the form~$Q_J(T)$ for some set~$T$ of size at most~$j$, where~$j$ is a positive integer. Write~$u=tj$ and~$R=\max\{1,r/u\}$.

\smallskip
\noindent\textup{(i)} Then
\begin{equation}\label{eq:periodic-count}
 |\mathcal S|\le M(F)(CR)^{3u}.
\end{equation}

\noindent\textup{(ii)} Suppose that at each step the witness set~$T$ may be chosen so that every vertex of~$T$ has more than~$s>0$ out-neighbors in~$E_J$. Then
\begin{equation}\label{eq:hit-count}
 |\mathcal S|\le M(F)(\ell+1)^{tp}(CR)^u,
 \qquad p=\left\lceil\frac rs\log(j+1)\right\rceil.
\end{equation}
The constant~$C$ is absolute.
\end{lemma}

\begin{proof}[\normalfont\bfseries Proof of Lemma~\ref{lem:count}]
Let~$Q_1,\ldots,Q_t$ be the successive quasi-kernels in a sequence belonging to~$\mathcal S$. In view of~\eqref{eq:aggregate}, we can choose a maximal quasi-kernel~$K$ of~$F$ such that, with~$S=\N_F[K]\cap E$,
\[
 U:=\bigcup_{i=1}^t Q_i\subseteq S,
 \qquad |S|\le r.
\]
For a given~$K$, Lemma~\ref{lem:layers} shows that the sequence is uniquely determined by~$U$. There are at most~$2^r$ possibilities for~$U$ and at most~$M(F)$ for~$K$, which proves~\eqref{eq:sequence-count}.

We now work with a witness set~$T_i\subseteq Q_i$ for each of the chosen quasi-kernels. Put
\[
 P=\bigcup_{i=1}^t T_i.
\]
The disjointness of the layers implies that the witness sets are disjoint as well. In particular,~$P\subseteq S$ and~$|P|\le u$. For fixed~$K$, the number of possible sets~$P$ is at most~$(CR)^u$ by~\eqref{eq:binom}.

To reconstruct the sequence from~$P$, it remains to identify the layer containing each of its vertices. This specifies all the sets~$T_i$, and our fixed choice rule then yields the original sequence through
\[
 F_1=F,\qquad Q_i=Q_{F_i}(T_i),\qquad
 F_{i+1}=F_i-\N_{F_i}[Q_i].
\]
We shall estimate the amount of additional information required to identify the layers in two different ways.

\medskip
\noindent\emph{Recording periodic layers.}
Let~$B=\lceil R\rceil$. When~$B>t$, recording the actual indices of the vertices in~$P$ requires at most~$B^u$ possibilities. Since~$B\le2R$, the bounds for the choices of~$K$ and~$P$ already give~\eqref{eq:periodic-count}.

It remains to consider~$B\le t$. The total cardinality of the layers is at most~$r$ by~\eqref{eq:unioncap}. Hence some residue class~$a$ modulo~$B$ satisfies
\[
 U_a=\bigcup_{\substack{1\le i\le t\\i\equiv a\pmod B}}Q_i,
 \qquad |U_a|\le r/B\le u.
\]
As~$U_a$ is a subset of~$S$, the same binomial estimate used for~$P$ bounds the number of possible sets~$U_a$ by~$(CR)^u$. Lemma~\ref{lem:layers} recovers the recorded layers from~$U_a$, and their indices are determined by~$a$ and~$t$.

A witness vertex~$v\in P$ has a known index if it belongs to~$U_a$. Otherwise, by the proof of Lemma~\ref{lem:layers}, it has an out-neighbor in every recorded layer before its own and none in any recorded layer after its own. Examining its arcs to these layers therefore leaves at most~$B$ possibilities for its index. Including the choice of~$a$, the layer information can be recorded in at most~$B(CR)^u B^u$ ways. Since~$B\le t\le u$ and~$B\le2R$, multiplying by the number of choices for~$K$ and~$P$ gives~\eqref{eq:periodic-count}, with a suitable absolute constant~$C$.

\medskip
\noindent\emph{Encoding indices by out-neighbors.}
Let
\[
 D_i=\N_{F_i}[Q_i]\cap E.
\]
By the definition of $r$ and the extension property,
we have $|D_i|\leq r$. Under the large out-degree hypothesis, every set~$\N_D(v)\cap D_i$ with~$v\in T_i$ has size greater than~$s$.

If~$T_i\ne\varnothing$, then $s<r$. Choose~$p$ vertices of~$D_i$ independently and uniformly with replacement. The probability that some set~$\N_D(v)\cap D_i$ with~$v\in T_i$ is missed is at most
\[
 |T_i|(1-s/r)^p\le j\exp(-ps/r)\le\frac{j}{j+1}<1.
\]
Thus there is a set~$L_i\subseteq D_i$ of size at most~$p$ meeting~$\N_D(v)$ for every~$v\in T_i$. If~$T_i=\varnothing$, take~$L_i=\varnothing$.

A witness in~$T_i$ has an out-neighbor in~$L_i$, but none in~$L_h$ for~$h>i$, because the vertices of~$L_h$ survive the deletion of~$\N_{F_i}[Q_i]$. Hence its index is given by
\[
 i=\max\{h:\N_D(v)\cap L_h\ne\varnothing\}
 \qquad(v\in T_i).
\]
The ordered family~$L_1,\ldots,L_t$, together with~$P$, therefore determines the sequence. Each~$L_i$ is a subset of~$E$ of size at most~$p$ and can be recorded, using a dummy symbol to fill unused positions, in at most~$(\ell+1)^p$ ways. Including the choices of~$K$ and~$P$ gives~\eqref{eq:hit-count}.

Whenever a sequence admits several possible records, choose one according to a fixed rule. The reconstruction procedures show that records associated with distinct sequences must be distinct.
\end{proof}

We now give a lower bound for the number of choices of a maximal quasi-kernel specified by a small witness set. The auxiliary residual~$G$ in the following lemma will allow us to impose additional conditions on the witnesses without deleting any vertices from the digraph in which the choice is made.

\begin{lemma}\label{lem:tests}
Let~$F$ be a residual digraph of~$D$, and let~$W\subseteq E$ have cardinality~$w>0$. Assume that
\[
|\N_F[Q]\cap W|\le b
\]
for every quasi-kernel~$Q$ of~$F$, and that
\[
|A(F[W\cap V(F)])|\le wd,
\]
where~$b>0$ and~$d\ge1$. Let~$j$ be a positive integer with
\[
j\le\max\{1,\lfloor w/(512d)\rfloor\}.
\]
Then, for every residual digraph~$G$ of~$F$ satisfying
\[
|W\cap V(G)|\ge w/4,
\]
there are at least~$(w/(16b))^j$ distinct maximal quasi-kernels of~$F$ of the form~$Q_F(T)$, where~$T\subseteq E_G$ and~$|T|\le j$.
\end{lemma}
\begin{proof}[\normalfont\bfseries Proof of Lemma~\ref{lem:tests}]
Consider the underlying undirected graph of~$G[W\cap V(G)]$. It has at most~$wd$ edges, so removing the vertices of degree greater than~$16d$ leaves at least~$w/8$ vertices of degree at most~$16d$. Choose an ordered independent~$j$-tuple from these vertices. At every choice, the number of available vertices is at least
\[
 \frac w8-(j-1)(16d+1)\ge\frac w8-\frac{17w}{512}\ge\frac w{16},
\]
since~$j-1\le w/(512d)$ and~$d\ge1$. Thus there are at least~$(w/16)^j$ such tuples.

Let~$I$ be the set of vertices of one such tuple. Applying Lemma~\ref{lem:lift} to~$I$ and a quasi-kernel of~$G-\N_G[I]$, we obtain a quasi-kernel~$R$ of~$G$ with~$I\subseteq\N_G[R]$. Choosing one vertex of~$R$ to cover each vertex of~$I$ gives a set~$T$ satisfying
\[
 T\subseteq R\subseteq\E(G)\subseteq E_G,
 \qquad |T|\le j,\qquad I\subseteq\N_G[T].
\]
Since~$R$ extends to a quasi-kernel of~$F$, the set~$T$ is contained in a maximal quasi-kernel of~$F$. In particular, $Q_F(T)$ is well defined. Whatever the choice made by the fixed rule, we have
\[
I\subseteq\N_G[T]\subseteq\N_F[Q_F(T)].
\]
Make these choices according to fixed rules, thereby associating a maximal quasi-kernel of~$F$ with each ordered independent~$j$-tuple. For any given output~$Q$, all the vertices of its preimages lie in~$\N_F[Q]\cap W$. Hence there are at most~$b^j$ such tuples for each output. Dividing~$(w/16)^j$ by~$b^j$ gives the required lower bound.
\end{proof}

\section{Auxiliary deletions}\label{sec:control}

Before applying the large out-degree estimate in Lemma~\ref{lem:count}, we make two reductions. We use the full-union count to reduce the number of maximal quasi-kernels, and the periodic-layer count to find efficient deletions of vertices of small out-degree. In both reductions, the cost is measured in terms of vertices belonging to~$E$.

\begin{lemma}\label{lem:thin}
If~$x\ge16$, then~$D$ has a residual digraph~$H$ with~$|E_H|\ge3\ell/4$ for which
\begin{equation}\label{eq:smallM}
\log M(F)\ll r/x
\end{equation}
holds for every residual digraph~$F$ of~$H$.
\end{lemma}

\begin{proof}[\normalfont\bfseries Proof of Lemma~\ref{lem:thin}]
Let~$t_0=\lfloor x/8\rfloor$. Note that~$t_0\asymp x$ and~$t_0r\le \ell/8$. Take a residual digraph~$J$ with~$|E_J|\ge7\ell/8$, and define
\[
m=\min_{J'}M(J'),
\]
where the minimum is taken over all digraphs~$J'$ obtained from~$J$ by fewer than~$t_0$ maximal quasi-kernel deletions. None of these digraphs is empty, since the total cost of such deletions is at most~$\ell/8$.

There are at least~$m$ ways to choose the next maximal quasi-kernel at each of the first~$t_0$ steps. Counting the ordered choices themselves, rather than the residual digraphs they produce, we obtain at least~$m^{t_0}$ deletion sequences. The full-union estimate~\eqref{eq:sequence-count} therefore gives
\[
m^{t_0}\le M(J)2^r.
\]
Consequently, there is a residual~$J'$ reached from~$J$ at cost at most~$t_0r$ for which
\[
 \log M(J')\le \frac{\log M(J)+r\log2}{t_0}.
\]

Starting with $H_0=D$, apply this estimate twice,
obtaining residuals $H_1$ and $H_2$. Each application costs at most~$\ell/8$, so the hypothesis~$|E_J|\ge7\ell/8$ holds when needed. Writing~$L_i=\log M(H_i)$, we have~$L_0\le \ell\log2$ and
\[
 L_{i+1}\ll\frac{L_i+r}{x}\qquad(i=0,1).
\]
Since~$\ell=rx$, it follows that~$L_2\ll L_0/x^2+r/x\ll r/x$. Take~$H=H_2$. Then~$|E_H|\ge3\ell/4$, and Lemma~\ref{lem:monotone} gives~\eqref{eq:smallM} for every residual of~$H$.
\end{proof}

For the second reduction, let~$W$ be a nonempty set of marked vertices in~$E_F$. The efficiency of a deletion of~$\N_F[I]$ is the ratio of the number of marked vertices removed to its cost. We consider only deletions by a marked singleton or by a maximal quasi-kernel of~$F$; each has positive cost. A local estimate for the maximum efficiency suffices to control the total cost of clearing~$W$.

\begin{lemma}\label{lem:efficiency}
Let~$F$ be a residual digraph of~$D$, let~$\varnothing\ne W\subseteq E_F$, and suppose that~$s\ge1$ and
\[
 |\N_F[\{v\}]\cap E|\le s\qquad(v\in W).
\]
Writing~$w=|W|$ and~$\eta$ for the maximum efficiency of the deletions described above, we have
\[
 \frac{w}{r\eta}\ll 1+s^{3/7}+\sqrt{\frac{s\log M(F)}r}.
\]
Consequently, all the vertices of~$W$ can be removed by a sequence of singleton and maximal quasi-kernel deletions of total cost
\begin{equation}\label{eq:clear-cost}
 \ll r\left(1+s^{3/7}+\sqrt{\frac{s\log M(F)}r}\right)\log(2w).
\end{equation}
\end{lemma}

\begin{proof}[\normalfont\bfseries Proof of Lemma~\ref{lem:efficiency}]
Put
\[
 z=\frac{w}{r\eta},\qquad b=r\eta=\frac wz,\qquad d=s\eta.
\]
Since the deletion of a marked singleton removes at least one marked vertex at cost at most~$s$, we have~$d\ge1$. By the definition of~$\eta$, each vertex of~$W$ has at most~$d$ out-neighbors in~$W$, and each maximal quasi-kernel of~$F$ covers at most~$b$ marked vertices, since its deletion costs at most~$r$. Thus
\[
 |A(F[W])|\le wd,\qquad |\N_F[Q]\cap W|\le b
\]
for every quasi-kernel~$Q$ of~$F$, by enlarging it to a maximal one. By the extension property, the same bounds hold in every residual~$J$ of~$F$, with~$W\cap V(J)$ in place of~$W$ in the induced subdigraph.

We may assume~$z\ge16$. Set
\[
 t=\lfloor z/8\rfloor,\qquad
 j=\max\{1,\lfloor w/(512d)\rfloor\},\qquad u=tj.
\]
Each quasi-kernel deletion removes at most~$b=w/z$ marked vertices, so at least~$w-tb\ge7w/8$ remain at every stage of a sequence of~$t$ such deletions. Lemma~\ref{lem:tests}, applied with both its digraphs equal to the current residual, gives at least~$(z/16)^j$ choices at each step of the form~$Q_J(T)$ with~$|T|\le j$. Fix one admissible witness set for each choice. By~\eqref{eq:periodic-count}, the resulting family of sequences satisfies
\[
 (z/16)^u\le M(F)\bigl(C\max\{1,r/u\}\bigr)^{3u}.
\]
Since~$w/d=rz/s$, we have
\[
 u\gg\frac{rz^2}{s}.
\]
If~$\log M(F)>u$, it follows that~$z\ll\sqrt{s\log M(F)/r}$. Otherwise, taking~$u$th roots in the preceding counting inequality gives
\[
 z\ll\max\{1,r/u\}^{3}\ll\max\{1,s/z^2\}^{3},
\]
whence~$z\ll1+s^{3/7}$. This proves the first assertion.

To prove~\eqref{eq:clear-cost}, repeatedly choose a deletion of maximum efficiency, marking only the surviving vertices of the original set~$W$. The singleton cost bound continues to hold, and the number of maximal quasi-kernels cannot increase. At a stage with~$m$ marked vertices, a deletion removing~$\Delta$ of them therefore has cost
\[
 \ll r\left(1+s^{3/7}+\sqrt{\frac{s\log M(F)}r}\right)\frac{\Delta}{m}.
\]
Every such deletion removes at least one marked vertex, and
\[
 \frac{\Delta}{m}\le \sum_{k=m-\Delta+1}^{m}\frac1k.
\]
Summing over the deletions until no marked vertex remains, the sums on the right together give~$\sum_{k=1}^w 1/k\ll\log(2w)$. The asserted total cost follows.
\end{proof}

\section{Large quasi-kernels}\label{sec:eligible}

We now combine the two reductions with the count for witnesses of large out-degree in Lemma~\ref{lem:count}. We use a threshold slightly larger than the total witness budget of order~$x^2$, so that recording the hitting sets costs little, while the estimate in Lemma~\ref{lem:efficiency} still allows us to remove the low-degree vertices cheaply.
\begin{proposition}\label{prop:eligible}
Every nonempty digraph $D$ satisfies
\[
\max_Q |N_D^+[Q]\cap E(D)|
\gg |E(D)|^{3/4},
\]
where the maximum is over all quasi-kernels of $D$.
\end{proposition}
\begin{proof}[\normalfont\bfseries Proof of Proposition~\ref{prop:eligible}]
We prove the equivalent bound~$r\gg x^3$. Since~$r\ge1$, the assertion holds when~$x$ is bounded. We may therefore assume that~$x$ is sufficiently large and that~$r\le x^3$, so~$\ell=rx\le x^4$. Let~$H$ be the residual digraph supplied by Lemma~\ref{lem:thin}, and put
\[
t=\lfloor x/8\rfloor,\qquad
j=\lfloor x/512\rfloor,\qquad
u=tj\asymp x^2,\qquad
s_0=\lceil x^2(\log(2x))^3\rceil.
\]

\medskip
\noindent\emph{The lower bound.}
We count sequences of~$t$ successive maximal quasi-kernel deletions from~$H$. Since each deletion has cost at most~$r$ and~$tr\le \ell/8$, every residual~$F$ encountered in such a sequence satisfies
\[
|E_F|\ge |E_H|-tr\ge 5\ell/8.
\]
For each such~$F$, mark the vertices in
\[
 W_0=\{v\in E_F:|\N_F(v)\cap E_F|\le s_0\}.
\]
Their singleton deletion cost is at most~$s=s_0+1$. If~$W_0\ne\varnothing$, Lemma~\ref{lem:efficiency} and~\eqref{eq:smallM} allow us to remove all of~$W_0$ at total cost
\[
 \ll r\left(1+s^{3/7}+\sqrt{s/x}\right)\log(2\ell)=o(\ell),
\]
since~$s\asymp x^2(\log(2x))^3$ and~$\ell\le x^4$. For sufficiently large~$x$, the cost is at most~$\ell/16$, uniformly in~$F$. Thus there is a residual digraph~$G$ with
\begin{equation}\label{eq:aux-residual}
|E_G|\ge |E_F|-\ell/16\ge 9\ell/16,
\qquad
|\N_F(v)\cap E_F|>s_0\quad(v\in E_G).
\end{equation}
We use~$G$ only to select witnesses for maximal quasi-kernels of~$F$; the deletions used to obtain~$G$ do not form part of the sequence being counted.

Take $W=E$ and $b=d=r$ in Lemma~3.2.
Since every quasi-kernel $Q$ of $F$ satisfies
$|N_F^+[Q]\cap E|\leq r$,
the remaining hypotheses follow from (4) and (11).
Thus the lemma applies with $w=\ell$ and
$j=\lfloor \ell/(512r)\rfloor$. It gives at least
\[
(\ell/16r)^j=(x/16)^j
\]
distinct maximal quasi-kernels~$Q_F(T)$ of~$F$, each admitting a witness set~$T\subseteq E_G$ of size at most~$j$. In particular, every vertex of~$T$ has more than~$s_0$ out-neighbors in~$E_F$.

Assign one such witness set to each of these quasi-kernels. Having chosen~$Q_F(T)$, we proceed to~$F-\N_F[Q_F(T)]$, rather than to a residual of~$G$. Thus the cost of each step remains at most~$r$.

There are at least~$(x/16)^j$ choices for the next maximal quasi-kernel at every stage. Consequently, the resulting family~$\mathcal S$ of deletion sequences satisfies
\begin{equation}\label{eq:final-lower}
|\mathcal S|\ge (x/16)^{tj}=(x/16)^u.
\end{equation}
Here two sequences are regarded as distinct if they differ in one or more of their chosen quasi-kernels.

\medskip
\noindent\emph{The upper bound.}
All the witness vertices used in the preceding construction satisfy the degree condition in~\eqref{eq:hit-count}. Applying that estimate with~$s=s_0$ and combining it with~\eqref{eq:final-lower}, we obtain
\begin{equation}\label{eq:final-comparison}
(x/16)^u
\le M(H)(\ell+1)^{tp}
\bigl(C\max\{1,r/u\}\bigr)^u,
\qquad
p=\left\lceil\frac{r}{s_0}\log(j+1)\right\rceil.
\end{equation}
We estimate the two factors preceding the last term. Lemma~\ref{lem:thin} gives
\[
\log M(H)\ll r/x\le x^2\asymp u,
\]
while~$r\le x^3$ and~$\ell\le x^4$ give
\[
 tp\log(\ell+1)\ll x\log(2x)+\frac{r}{x\log(2x)}=o(u).
\]
Thus, we can get
\[
M(H)(\ell+1)^{tp}\le \exp(O(u)).
\]
Absorbing this factor into the constant in~\eqref{eq:final-comparison} and taking~$u$th roots, we find that
\[
x\ll\max\{1,r/u\}.
\]
Since~$x$ is sufficiently large, it follows that
\[
r\gg xu\asymp x^3.
\]
Recalling that~$\ell=rx$, we obtain~$r^4\gg \ell^3$, as desired.
\end{proof}

We now deduce the covering estimate from
Proposition~5.1 by the iterative argument
of Spiro \cite[Lemma~3.3 and Section~4]{Spiro}.

\begin{proof}[\normalfont\bfseries Proof of Theorem~\ref{thm:main} and Theorem~\ref{thm:bounds}\textup{(i)}]
The first part of Theorem~\ref{thm:main} is precisely Proposition~\ref{prop:eligible}. To prove the second, we repeatedly apply the proposition to the digraph that remains after each deletion.

Suppose the current digraph~$F$ is nonempty and write~$h=|\E(F)|$. The proposition gives a quasi-kernel~$Q$ of~$F$ for which
\[
|\N_F[Q]\cap\E(F)|\ge c_0h^{3/4},
\]
where~$c_0>0$ is absolute. Set~$F'=F-\N_F[Q]$ and~$h'=|\E(F')|$. By~\eqref{eq:eligible-monotone},
\[
h'\le h-|\N_F[Q]\cap\E(F)|
\le h-c_0h^{3/4}.
\]
Consequently,
\[
h^{1/4}-(h')^{1/4}
\ge \frac{h-h'}{4h^{3/4}}
\ge \frac{c_0}{4},
\]
where the first inequality follows from concavity.

The quantity~$|\E(F)|^{1/4}$ therefore decreases by at least~$c_0/4$ at every step. As a nonempty digraph always has an eligible vertex, the process terminates after at most~$4\ell^{1/4}/c_0$ deletions.

The neighborhoods removed during this process form a partition of~$V(D)$. By repeated application of Lemma~\ref{lem:lift}, each of the chosen quasi-kernels extends to a quasi-kernel of~$D$ whose closed out-neighborhood contains the corresponding deleted block. We have thus covered~$V(D)$ by the closed out-neighborhoods of~$O(\ell^{1/4})$ quasi-kernels of~$D$.

Finally, if~$w$ is a nonnegative weight function, at least one member~$Q$ of this covering family satisfies
\[
w(\N_D[Q])\gg \frac{w(V(D))}{\ell^{1/4}}.
\]
Taking unit weights and using~$\ell\le n$ gives~$\max_Q|\N_D[Q]|\gg n^{3/4}$. The corresponding assertion for the empty digraph is immediate.
\end{proof}

\subsection*{Acknowledgements}
The work was supported by the National Natural Science Foundation of China (Nos. 12261073, 12471336), the 111 Project (D20035).

\subsection*{Declaration on the use of generative AI}

During the preparation of this paper, the authors used ChatGPT for mathematical discussion and English language editing. The authors take full responsibility for the mathematical content, references, and final manuscript.

\end{document}